\documentclass[12pt]{amsart}
\DeclareFontFamily{OML}{script}{}{}
\DeclareFontShape{OML}{script}{m}{it}
{ <5-20> rsfs10 }{}
\DeclareMathAlphabet{\mathscript}{OML}{script}{m}{it}

\renewcommand{\mathcal}[1]{{\mathscript #1}\hspace{0.2ex}}
\usepackage{cite}
\usepackage{color}

\usepackage[pagewise]{lineno}

\usepackage{cite}
\ifx\red\undefined
\newcommand{\red}{\color{red}}

\fi

\usepackage{graphicx,graphics}
\usepackage{pifont}
\usepackage{amsthm}
\usepackage{bm}
\usepackage{amscd}
\usepackage{amsmath}
\usepackage{latexsym}
\usepackage{amsfonts}
\usepackage{amssymb}
\usepackage{color}
\usepackage[notref,final]{showkeys}

\usepackage[ansinew]{inputenc}
\usepackage[encapsulated]{CJK}

\ifx\text\undefined
\newcommand{\text}{\mbox}
\fi
\ifx\operatorname\undefined
\newcommand{\operatorname}{\mathop}
\fi

\newcommand{\ki}{{\mbox{\raise.5ex\hbox{$\chi$}}\hspace{.2ex}}}

\renewcommand{\epsilon}{\varepsilon}

\renewcommand{\bar}{\overline}

\newcommand\be{\begin{equation}}
\newcommand\ee{\end{equation}}
\newcommand\bea{\begin{eqnarray}}
\newcommand\eea{\end{eqnarray}}
\newcommand\beaa{\begin{eqnarray*}}
\newcommand\eeaa{\end{eqnarray*}}

\renewcommand{\leq}{\leqslant}
\renewcommand{\ge}{\geqslant}
\renewcommand{\geq}{\geqslant}

\newenvironment{eqa}{\begin{equation}%
  \begin{array}{rcl}}{\end{array}\end{equation}}
\newcommand\beqa{\begin{eqa}}
\newcommand\eeqa{\end{eqa}}

\numberwithin{equation}{section}

\newtheorem{thm}{Theorem}[section]

\newtheorem{lem}{Lemma}[section]
\newtheorem{rem}{Remark}[section]

\theoremstyle{definition}
\newtheorem{defn}{Definition}[section]

\newcommand{\void}[1]{}

\def\R{\mathbb{R}}

\begin{document}\begin{CJK}{UTF8}{gkai}

\title[LIOUVILLE-TYPE THEOREMS AND EXISTENCE RESULTS]{LIOUVILLE-TYPE THEOREMS AND EXISTENCE OF SUPERSOLUTIONS FOR FULLY NONLINEAR EQUATIONS WITH NONLINEAR GRADIENT TERMS}
\author{Qingcong Song and Zhengce Zhang }
\date{\today}
\address[Qingcong Song]{School of Mathematics and Statistics, Xi'an Jiaotong University,
Xi'an, 710049, P. R. China}
\email{songqingcong2020@163.com}
\address[Zhengce Zhang]{School of Mathematics and Statistics, Xi'an Jiaotong University,
Xi'an, 710049, P. R. China}
\email{zhangzc@mail.xjtu.edu.cn}
\thanks{Corresponding author: Zhengce Zhang}
\thanks{ }

\maketitle
\begin{abstract}
We consider Liouville-type theorems for positive supersolutions of the equation involving Pucci's extremal operator
$$-\mathcal{M}^-_{\lambda,\Lambda}(D^2u)= u^p|\nabla u|^q\ \ \ \mathrm{in}\ \mathbb{R}^N,$$
where $N>2$, $0<\lambda<\Lambda$, $p\geq0$ and $q>0$. We first establish the Liouville-type theorem for positive continuous viscosity supersolution of the equation in the range $0< q\leq 1$, exploiting a lower bound estimate of any positive viscosity supersolution of the equation. Furthermore, in order to expand the scope of $q$ to $q>0$ and obtain optimal critical exponent, we also consider the Liouville-type theorem for positive radial classical supersolution and existence of supersolutions in the radial setting.
\end{abstract}

\maketitle
\section{INTRODUCTION AND RESULTS}
The paper is concerned with positive supersolutions for the following equation
\begin{equation}\label{1.1}
-\mathcal{M}^-_{\lambda,\Lambda}(D^2u)= u^p|\nabla u|^q\ \ \ \mathrm{in}\ \mathbb{R}^N,
\end{equation}
where $N>2$, $0<\lambda<\Lambda$, $p\geq0$ and $q>0$. For $M\in S_N$, where $S_N$ stands for the space of real $N \times N$ symmetric matrices, we define Pucci's extremal operators
$$\mathcal{M}^+_{\lambda,\Lambda}(M) := \sup_{A \in \mathcal{A}_{\lambda,\Lambda}} \operatorname{tr}(A M)=\Lambda \sum_{e_i > 0} e_i + \lambda \sum_{e_i < 0} e_i,$$
$$\mathcal{M}^-_{\lambda,\Lambda}(M) := \inf_{A \in \mathcal{A}_{\lambda,\Lambda}} \operatorname{tr}(A M)=\lambda \sum_{e_i > 0} e_i + \Lambda \sum_{e_i < 0} e_i,$$
where $\mathcal{A}_{\lambda,\Lambda}=\{A\in S_N:\lambda I \leq A \leq \Lambda I\}$($I$ is the identity matrix) and $e_i, \ i=1,2,\cdots,N,$ are the eigenvalues of matrix $M$.

Pucci's extremal operators, as a class of fully nonlinear uniformly elliptic operators, play a crucial role in the regularity theory for fully nonlinear elliptic equations, and frequently arise in stochastic optimal control problems, game theory and financial mathematics, particularly in the modeling of markets with uncertain volatility, such as \cite{MAA13}, \cite{PJJ12}, \cite{XL1}, \cite{WH2}, and\cite{P3}.

According to the definition of Pucci's operators, they may also be considered as perturbations of Laplace operators. Especially, equation \eqref{1.1} with $\lambda=\Lambda=1$ and $q=0$, reduces to the well-known Lane-Emden equation, i.e.,
\begin{equation}\label{1.2}
-\Delta u=u^p\ \ \ \mathrm{in}\ \mathbb{R}^N \ (N>2).
\end{equation}
In the pioneering reference, Gidas and Spruck \cite{GS4} identified the critical Sobolev exponent $p^*=\frac{N+2}{N-2}$ as the sharp threshold for the
existence of positive entire solutions for equation \eqref{1.2}. Moreover, Serrin and Zou \cite{SZ5} generalized the nonexistence of positive supersolutions of \eqref{1.2}, where $0<p\leq \frac{N}{(N-2)_+}$, which is the optimal condition. For the case with gradient terms, equation \eqref{1.1}, when $\lambda=\Lambda=1$ and $p=0$, reduces to the stationary case of the viscous Hamilton-Jacobi equation, i.e.,
\begin{equation}\label{1.3}
-\Delta u=|\nabla u|^q\ \ \ \mathrm{in}\ \Omega.
\end{equation}
Lions \cite{P8} asserted that any classical solution of \eqref{1.3} with $q>1$ in $\mathbb{R}^N$ has to be constant. 

For the case with mixed reaction terms involving the product of the function and its gradient, we refer the readers to the survey works \cite{MML10}, \cite{MJA9}, \cite{GE11}, \cite{CHZ15} and \cite{MP18}. In \cite{MJA9}, the authors obtained  the Liouville-type theorem of the inequality \begin{equation*}
-\Delta u\geq f(u)|\nabla u|^q\ \ \ \mathrm{in}\ \mathbb{R}^N \ ,\ 0<q\leq\frac{N}{N-1}\ \text{and} \ \int_{0}^{\delta} \frac{f(t)}{t^\theta}\, dt=\infty,
\end{equation*} where $N>2, \delta>0$, $f\in C([0,\infty))$ is positive in $(0,\infty)$, $\theta=\frac{(2-q)(N-1)}{N-2}$. Especially, when $f(u)=u^p(p>0)$ in \cite{MJA9}, the conditions for the Liouville-type theorem of \begin{equation}\label{1.4}
-\Delta u\geq u^p|\nabla u|^q\ \ \ \mathrm{in}\ \mathbb{R}^N \ (N>2),
\end{equation}   are $p,q>0$ and $p(N-2)+q(N-1)\leq N$. Besides, Caristi and Mitidieri \cite{GE11} focused on studying the inequality \eqref{1.4}
and obtained that any positive solution of \eqref{1.4} with $p(N-2)+q(N-1)\leq N$ and $p+q>1,$ must be constant. In addition, for \eqref{1.4}, 
there exists a positive, nonconstant and bounded classical solution of the form \mbox{$C(1+|x|^2)^{-\alpha}$} for suitable $\alpha, C>0$ under the condition that $p,q\geq 0$ and $p(N-2)+q(N-1)>N.$

As we all know, the Liouville-type theorem for supersolutions of the equations
involving the $m$-Laplacian operator was proved by \cite{CHZ15}, \cite{F20}, \cite{G19}, \cite{MP18} and other references therein. In \cite{CHZ15}, Chang, Hu and Zhang studied a Liouville-type theorem for
supersolution of \begin{equation}\label{2.4}
-\Delta_m u\geq u^p|\nabla u|^q\ \ \ \mathrm{in}\ \mathbb{R}^N \  (N>2) ,
\end{equation}under the condition that $1<m<N,\ p,q\geq0$ and 
$p(N-m)+q(N-1)<N(m-1)$. The result was obtained first under the case $p+q-m+1>0$ by Mitidieri and Pohozaev
in \cite[Theorem 15.1]{MP18}, and also in the case $p+q-m+1\leq0$ by Filippucci in \cite[Corollary 1.5 and 1.6]{F20} (the only case
not considered was $p=0$). It is worth noting that Goffi \cite[Corollary 1.3]{G19} reached the endpoint using different methods and obtained that any distributional solution to the inequality $-\Delta_m u\geq |\nabla u|^q$ in $\mathbb{R}^N$ must be a.e. constant in $\mathbb{R}^N$ provided that $m-1<q\leq \frac{N(m-1)}{N-1}$ and $1<m<N$. The result relied on interior integral gradient estimates of Morrey-type and they also considered the (sharp) global H\"{o}lder regularity of distributional semi-solutions to this
class of diffusive PDEs with first-order terms. 

As soon as $\lambda<\Lambda$, Pucci's operators lose the linear and variational structures. Nevertheless, equations similar to \eqref{1.2}-\eqref{2.4} have been extensively studied. For convenience, let us introduce the following notations:
$$\beta=\frac{\Lambda}{\lambda}(N-1) + 1 \ \  \  \text{and} \ \ \ \frac{\beta+2}{\beta-2}<p^*_-<\frac{N+2}{N-2}.$$
Obviously, $\beta>2$ when $N>2.$ Felmer and Quaas \cite{PA6} proved that $-\mathcal{M}^-_{\lambda,\Lambda}(D^2u)= u^p$ has a radial positive solution in $\mathbb{R}^N$ if and only if $p\geq p^*_-$. Unfortunately, $p^*_-$ is not explicitly known. Besides, the case of entire supersolutions has been considered in \cite{AF7}, where Cutr\`i and Leoni proved that there exists a positive solution of 
$-\mathcal{M}^-_{\lambda,\Lambda}(D^2u)\geq u^p\ \mathrm{in}\ \mathbb{R}^N$
if and only if $p>\frac{\beta}{\beta-2}$. Furthermore, Liouville property for suitable viscosity solutions of  \begin{equation}\label{1.7}
-\mathcal{M}^-_{\lambda,\Lambda}(D^2u)\geq u^p|\nabla u|^q\ \ \ \text{in} \ \mathbb{R}^N\ (N>2), 
\end{equation}  when $0<q<1,\ p>0$ and $p(\beta-2)+q(\beta-1)\leq\beta$ was deduced in \cite[Theorem 3.1]{BD16}, by finding the bound of $m(R)R^{\beta-2}:=\inf_{x\in B_R} u(x)R^{\beta-2}$ through a different choice of the test function $\varphi$.  

Inspired by the above references, the first main result in the paper deals with the case when $0< q\leq1$ using a method different from that in \cite[Theorem 3.1]{BD16}. It is worth noting that our method remains valid in the case $p=0$ or $q=1$.

 \begin{thm}\label{thm:1.1}
Assume $N>2$, $0<\lambda<\Lambda$, $p\geq0$ and $0< q\leq 1$. Let $u\in C(\mathbb{R}^N)$ be a positive viscosity supersolution of \eqref{1.1}. If $p(\beta-2)+q(\beta-1)< \beta,$
then $u$ is a constant.
\end{thm}

Recently, Cirant and Goffi \cite{MA14} formulated Conjecture 3.3, which states that any nonnegative solution to \eqref{1.7} is constant provided that $p(\beta-2)+q(\beta-1)\leq\beta$, $p\geq0$, $q>1$. But they didn't give the proof of Conjecture 3.3, which provided inspiration for our paper. For the purpose of studying the case when $q>0$, we next consider the radial solution. The problem is reduced to a radial one, and a further change of variables transforms it into a singular one-dimensional initial-value problem. Interestingly, influenced by research methods, Theorem 1.2 in the radial setting allows the critical exponent case, whereas Theorem 1.1 in the nonradial setting requires a strict subcriticality condition. In what follows we state our remaining main results. 

\begin{thm}\label{thm:1.2}
Assume $N>2$, $0<\lambda<\Lambda$ and $p\geq0$ and $q>0$. Let $u\in C^2(\mathbb{R}^N)$ be a positive radial classical supersolution of \eqref{1.1}. If $p(\beta-2)+q(\beta-1)\leq \beta,$
then $u$ is a constant.
\end{thm}

Finally, we use Peano's result and Schauder's fixed point theorem for an integral operator in a suitable space of functions to prove the existence results. 
\begin{thm}\label{thm:1.3}
Assume $N>2$, $0<\lambda<\Lambda$, $p\geq0$ and $q>0$. If $p(\beta-2)+q(\beta-1)> \beta$, then there exists a positive, non-constant, continuous, radial viscosity supersolution of \eqref{1.1}.
\end{thm}

With regard to the existence results, they are obtained either by explicit construction in some cases, or by employing Schauder's fixed point theorem for an
integral operator in a suitable space of functions. In the paper, we employ these two methods separately to establish the existence of solutions. Cirant and Goffi \cite{MA14} proved that for suitable constants $\delta, \ C_\delta>0$, the function $v(x)=C_\delta(1+|x|^2)^{-\frac{\delta}{2}}$ is a non-constant nonnegative classical solution to the inequality \eqref{1.7}
when $p\geq0,$ $q>1$ and $p(\beta-2)+q(\beta-1)>\beta$. Inspired by \cite{MA14}, by a simple calculation, choosing $\delta$ such that $0<\delta<\beta-2$ and $\delta(p+q-1)\geq 2-q$, we obtain that for $C_\delta>0$ small enough, $v(x)=C_\delta(1+|x|^2)^{-\frac{\delta}{2}}$ is a non-constant positive classical solution to the inequality \eqref{1.7} when $p,q\geq0$ and $p(\beta-2)+q(\beta-1)>\beta$.  
\begin{rem}\label{rem:1.1}
 It is worth mentioning that the critical exponent $p(\beta-2)+q(\beta-1)= \beta$ of Theorem 1.2 is sharp in the class of positive radial classical supersolutions of \eqref{1.1}. This would agree with the linear case, since $\beta\to N$ when $\lambda / \Lambda \to 1$. 
 \end{rem}

The rest of the paper is organized as follows. Section 2 recalls the necessary preliminaries on the Pucci extremal operators. Section 3 establishes the proof of Theorem 1.1. Section 4 is devoted to the proofs of Theorem 1.2 and Theorem 1.3.

\section{PRELIMINARIES}
We assume throughout the paper that $f$ is a continuous function in  $\Omega$ and $\lambda<\Lambda$ are two positive constants. 
\begin{defn}\label{def2.1} A continuous function $u:\Omega\to \mathbb{R}$ is a viscosity supersolution of \eqref{1.1}, when the following condition holds:\\ if $x_0 \in \Omega$, $\varphi \in C^2(\Omega)$ and $u-\varphi$ has a local minimum at $x_0$, then
 $$-\mathcal{M}^-_{\lambda,\Lambda}(D^2\varphi(x_0)) \geq u^p(x_0)|\nabla \varphi(x_0)|^q.$$
\end{defn}
We will make use of the following Comparison Principle, the proof of which relies on the doubling-of-variables technique (see e.g. \cite{CIL22} and \cite{I21}).
\begin{lem}\label{lem2.1}(\cite[Theorem 2.1]{AF7})(Comparison
Principle) Let $\Omega \subset \mathbb{R}^N$ be a bounded open set, $u,v\in C(\bar\Omega)$ and $f \in C(\Omega)$. If $u$ and $v$ are respectively a viscosity supersolution and a viscosity subsolution of
$\mathcal{M}^-_{\lambda,\Lambda}(D^2 u) = f(x)$ and if $u \ge v$ on $\partial\Omega$, then $u \ge v$ in $\Omega$.
\end{lem}
Strong Maximum Principle is stated as follows. We denote by $\overline{S}(\lambda,\Lambda,f)$ the space of continuous functions $u$ in $\Omega$ such that $-\mathcal{M}^-_{\lambda,\Lambda}(D^2u(x))\geq f$ in the viscosity sense in $\Omega.$ 
\begin{lem}\label{lem2.1}(\cite[Proposition 4.9]{XL1})(Strong Maximum Principle) Let $u\in \overline{S}(\lambda,\Lambda,0)$ in $\Omega$, where $\Omega$ is a domain of $\mathbb{R}^N$. Assume that $u\geq 0 $ in $\Omega$ and $u(x_0)=0$ for some $x_0\in\Omega$. Then $u\equiv0$ in $\Omega$.
\end{lem}
We state a list of the basic properties of $\mathcal{M}^-_{\lambda,\Lambda}$ that we will use later.
\begin{lem}\label{lem2.3}(\cite[Lemma 2.10]{XL1}) Let $M$ and $N$ be two symmetric matrices, then\\
(1)$\mathcal{M}^-_{\lambda,\Lambda}(\alpha M)=\alpha \mathcal{M}^-_{\lambda,\Lambda}(M) \ (\alpha\geq 0)$;\\
(2)$\mathcal{M}^-_{\lambda,\Lambda}(M)+\mathcal{M}^-_{\lambda,\Lambda}(N)\leq\mathcal{M}^-_{\lambda,\Lambda}(M+N)\leq\mathcal{M}^+_{\lambda,\Lambda}(M)+\mathcal{M}^-_{\lambda,\Lambda}(N)$.
\end{lem}
We recall the following lemma, which plays a crucial role in computing the Pucci's operator on radial functions.
\begin{lem}\label{lem2.4}(\cite[Lemma 3.1]{AF7}) Suppose that $\varphi:(0,\infty)\to \mathbb{R}$ is a $C^2$ function. For every $x\in \mathbb{R}^N\setminus\{0\}$, the eigenvalues of the Hessian matrix of the radial function $\Phi(x)=\varphi(|x|)$ are $\varphi''(|x|)$, which is simple, and $\varphi'(|x|)/|x|$, which has multiplicity $(N-1).$
\end{lem}
\section{LIOUVILLE-TYPE THEOREM OF VISCOSITY SUPERSOLUTIONS}

\begin{lem}\label{lem5.2}Let $\Omega$ be an exterior domain and $u:\R^N\to (0, \infty)$ be continuous. Assume $u$ is a viscosity supersolution of $$-\mathcal{M}^-_{\lambda,\Lambda}(D^2 u)\geq0 \quad
\text{in}\;\; \Omega.$$
Then, for any positive $\theta\geq\beta-2$, there exists a constant $k > 0$ such that 
$$u(x) \geq k |x|^{-\theta} \quad  \text{ in } \ \bar\Omega \cap \{|x|\geq1\}.$$
\end{lem}
\begin{proof} Choose $R>1$ large enough so that
$\{|x|\geq R\}\subset \Omega$. For $\varepsilon_0\in(0,\frac{1}{2})$,
we define $$\varphi_{\theta} (x) :=
\begin{cases}
|x|^{-\theta}, \ \ &\text{ if } |x| \geq \varepsilon_0,
\\[2mm]
\varepsilon_0^{-\theta},  &\text{ if } |x| <\varepsilon_0.
\end{cases}
$$
By Lemma 2.4, we have in $B_R^c$
$$-\mathcal{M}^-_{\lambda,\Lambda}(D^2 \varphi_{\theta})=-\lambda \varphi''_{\theta}-\frac{\Lambda (N-1)}{|x|}\varphi'_{\theta}=\left[\Lambda(N-1)-\lambda(\theta+1)\right]\theta|x|^{-\theta-2}\leq0.
$$
Define $k = \varepsilon_0^{\theta} \min_{|x| \leq R} u$. 
From the continuity of $u$ it follows that $k>0$. For any $\varepsilon >0$, we define 
$$v_{\varepsilon} (x) := k\varphi_{\theta} (x) - \varepsilon.$$
It is easy to see that $-\mathcal{M}^-_{\lambda,\Lambda}(D^2 v_{\varepsilon} )\leq0$ in $B_R^c$. Since $\theta > 0$, there exists $R_{\varepsilon}>R$ large enough so that $v_{\varepsilon} \leq 0$ for $|x| \geq R_{\varepsilon}$. For $|x|\leq R$, $v_{\varepsilon}(x)<\varepsilon_0^{\theta} (\min_{|x| \leq R} u) \varphi_{\theta} (x)\leq u(x)$. Since 
$$-\mathcal{M}^-_{\lambda,\Lambda}(D^2 v_{\varepsilon})\leq0\leq -\mathcal{M}^-_{\lambda,\Lambda}(D^2 u)\quad  \text{ in }\{R<|x|<R_{\varepsilon}\},$$
we have from Lemma 2.1 that $v_\varepsilon \leq u$ in $\{R<|x|<R_{\varepsilon}\}.$ Besides, $v_{\varepsilon}<u$ in $\{|x| \geq R_{\varepsilon}\}\cup\{|x| \leq R\}$ , which implies $v_\varepsilon \leq u$ in $\R^N$. Letting $\varepsilon \rightarrow 0$, we obtain $u(x) \geq k |x|^{-\theta}$ in $ \bar\Omega \cap \{|x|\geq1\}.$
\end{proof}
The next lemma is one of the key ingredients in proving Theorem 1.1. We prove that if $u$ is a positive supersolution to $-\mathcal{M}^-_{\lambda,\Lambda}(D^2 u)\geq u^{p} |\nabla u|^{q}$ in an exterior domain $\Omega$, then we can further improve the lower bound of $u$. 
\begin{lem}\label{lem5.3}Suppose that $p \geq 0$, $0< q\leq 1$ and 
$p(\beta-2)+q(\beta-1)< \beta.$ Let $\Omega$ be an exterior domain. Assume that $u:\R^N\to (0, \infty)$ is continuous and satisfies
\begin{equation}\label{eq5.1}
-\mathcal{M}^-_{\lambda,\Lambda}(D^2 u)\geq u^{p} |\nabla u|^{q}\quad
\text{in}\ \ \Omega
\end{equation}
in the viscosity sense. Then, for any $\theta>0$, there exists a constant $C(\theta, \Omega, u)$ such that 
\begin{equation}\label{eq5.2}
u(x) \geq C |x|^{-\theta}\quad  \text{ in }\;\; \bar \Omega \cap \{|x| \geq 1 \}.
\end{equation}
\end{lem}
\begin{proof}
Using Lemma 3.1, \eqref{eq5.2} holds for any $\theta \in \left[ \beta-2,\infty\right)$. Hence, it is enough to prove \eqref{eq5.2} only for $\theta \in \left( 0, \beta-2 \right)$.
Let $\sigma>0$  and suppose that for some constant $C_{\sigma}$,
we have
\begin{align}\label{5.1}
u(x) &\geq C_{\sigma} |x|^{-\sigma}\quad \text{in}\; \bar\Omega\cap\{|x|\geq 1\}.
\end{align}
This clearly holds for $\sigma\in\left[\beta-2 , \infty \right)$ by Lemma 3.1. Using \eqref{5.1} and \eqref{eq5.1}, we derive
\begin{equation}\label{5.2}
-\mathcal{M}^-_{\lambda,\Lambda}(D^2 u)\geq C_\sigma^p |x|^{-p\sigma}|\nabla u|^q \quad \text{in}\;\; \Omega\cap\{|x|\geq 1\}.
\end{equation}

Now, consider $\sigma_1$ such that $0<\sigma_1<\sigma$.
We claim that, for $\tilde\varphi_{\sigma_1}(x):= c |x|^{-\sigma_1}$, where $c$ is a positive constant, if we have
\begin{equation}\label{5.3}
-\mathcal{M}^-_{\lambda,\Lambda}(D^2 \tilde\varphi_{\sigma_1}(x))< C_\sigma^p |x|^{-p\sigma}|\nabla \tilde\varphi_{\sigma_1}|^q \quad \text{in}\;\; \Omega\cap\{|x|\geq r_{\sigma_1}\},
\end{equation}
and some $r_{\sigma_1}>1$, then for some constant $C_{\sigma_1}$, we have
\begin{equation}\label{5.4}
u(x) \geq C_{\sigma_1} |x|^{-\sigma_1} \text{ in } \bar \Omega \cap \{|x| \geq 1 \}.
\end{equation}
We set $r_{\sigma_1}$ large enough so that $\{|x|\geq r_{\sigma_1}\} \subset \Omega$. To prove this claim, since $u$ is positive in $\bar\Omega$ and also continuous, it is sufficient to prove \eqref{5.4} for $|x|\geq r_{\sigma_1}$. 
From \eqref{5.3} and $0< q\leq 1$, we get that for $k \in (0,1)$ and $|x| \geq r_{\sigma_1}$,
$$-\mathcal{M}^-_{\lambda,\Lambda}\left(D^2\left( k\tilde\varphi_{\sigma_1}(x)\right)\right)
=-k\mathcal{M}^-_{\lambda,\Lambda}(D^2 \tilde\varphi_{\sigma_1}(x)) 
< k^{q}  C_{\sigma}^p |x|^{-p \sigma} |\nabla \tilde\varphi_{\sigma_1}|^{q} 
=   C_{\sigma}^p |x|^{-p \sigma} |\nabla (k \tilde\varphi_{\sigma_1})|^{q}. $$
Choose $k$ small enough such that $u(x) \geq k {\tilde\varphi_{\sigma_1}}(x)$ when $|x| = r_{\sigma_1}$. Let $\varepsilon \in (0,1)$ be small and define 
$$\psi(x) := k{\tilde \varphi_{\sigma_1}} (x) -\varepsilon.$$
Therefore, 
$$-\mathcal{M}^-_{\lambda,\Lambda}(D^2 \psi(x))< C_{\sigma}^p |x|^{-p \sigma} |\nabla\psi|^{q}\ \text{ for } |x| \geq r_{\sigma_1}. $$
So $\psi$ is a strict viscosity subsolution of $-\mathcal{M}^-_{\lambda,\Lambda}(D^2 v)=C_{\sigma}^p |x|^{{-p \sigma}} |\nabla v(x)|^{q}$ in $\{|x| \geq r_{\sigma_1}\}$ and by \eqref{5.2}, $u$ is a viscosity supersolution of the same equation.

We claim that $u\geq\psi$ in $A:=\{|x| \geq r_{\sigma_1}\}.$ By contradiction let us assume $u\ngeq \psi$ in $A$. We find that $u(x) >\psi(x)$ when $|x| = r_{\sigma_1}$ and $\psi(x)\to-\varepsilon<0<u(x)$ when $|x|\to\infty.$ Thus, suppose that there exists $|x_0| >r_{\sigma_1}$ such that $$\rho_0:=\psi(x_0)-u(x_0)=\max_{A} (\psi-u)>0.$$
Define $\varphi(x) := \psi(x) - \rho_0$. It follows that $\varphi(x)\leq u(x)$, $\varphi(x_0)=u(x_0)$ and $\nabla\varphi (x_0)=\nabla \psi(x_0) \neq 0$. Thus, applying the definition of viscosity supersolution, we obtain 
$$-\mathcal{M}^-_{\lambda,\Lambda}(D^2 \psi(x_0))=-\mathcal{M}^-_{\lambda,\Lambda}(D^2 \varphi(x_0))\geq C_{\sigma}^p |x_0|^{-p \sigma} |\nabla \varphi(x_0)|^{q}=C_{\sigma}^p |x_0|^{-p \sigma} |\nabla \psi(x_0)|^{q},$$ which is a contradiction. Hence, we have $u\geq \psi$ in $A$. Letting $\varepsilon\to 0$, we get
\eqref{5.4}. Thus, we have proved that for any $0<\sigma_1<\sigma$, if \eqref{5.3} holds, then \eqref{5.4} also holds provided \eqref{5.1} is satisfied.

\noindent {Case 1.} Suppose $q=1$.

Since $p(\beta-2)+q(\beta-1)< \beta, $ we have $p(\beta-2)<1.$ Set $\sigma=\beta-2.$ Then \eqref{5.1} holds by Lemma 3.1. Choose $\theta\in(0,\sigma)$ and let $\varphi_{\theta}(x):= |x|^{-\theta}$. It is easily seen that for  $|x|>1$,
\begin{equation*}
\begin{aligned}
&-\mathcal{M}^-_{\lambda,\Lambda}(D^2 \varphi_{\theta})-C_{\sigma}^p |x|^{-p\sigma}|\nabla \varphi_{\theta}|^q\\
=&\left[\Lambda(N-1)-\lambda(\theta+1)\right]\theta|x|^{-\theta-2}-C_{\sigma}^p \theta^q|x|^{-p\sigma-q(\theta+1)}\\
=&|x|^{-p\sigma-q(\theta+1)}\left[\theta\left(\Lambda(N-1)-\lambda(\theta+1)\right)|x|^{-\theta-2+p\sigma+q(\theta+1)}-C_{\sigma}^p \theta^q\right].
\end{aligned}
\end{equation*}
Note that for $|x|\geq r_{\sigma_1}$ large enough, \eqref{5.3} holds with $\theta=\sigma_1$ since $$p\sigma+q(\theta+1)\leq p(\beta-2)+\theta+1<\theta+2.$$
Thus, \eqref{5.4} holds for any $\sigma_1=\theta\in(0,\beta-2)$, i.e., \eqref{eq5.2} holds.
\medskip\\
\noindent{Case 2.} Suppose that $0< q<1$ and $p(\beta-2)\leq 2-q$.

 For any 
$\sigma_1<\sigma= \beta-2,$ let $\varphi_{\sigma_1}(x):= |x|^{-\sigma_1}.$ We have
$$p\sigma+q(\sigma_1+1)\leq p(\beta-2)+q(\sigma_1+1)\leq 2-q+\sigma_1q+q<\sigma_1+2.$$
Therefore, letting $\sigma_1=\theta$, we can finish the proof as before. 
\medskip\\
\noindent{Case 3.} Suppose that $0< q<1$ and $p(\beta-2)> 2-q$. 

Since $p(\beta-2)+q(\beta-1)< \beta, $ choose $\epsilon \in (0, 2-q)$ small enough such that \begin{align}\label{5.6}
p(\beta-2)+q(\beta-1)+\epsilon< \beta.
\end{align} 
Next we show that given any $\theta\in (0, \beta-2)$, we can find a finite number of pairs $(\sigma_{i+1}, \sigma_{i})$, 
$i=0,1, 2, \cdots, k-1$, such that $\sigma_0=\beta-2$ and
${ \sigma_{k}}\leq \theta$. Define the function
$$\mathfrak{g} (\ell) =\frac{p \ell +q-2+\epsilon}{1-q}.$$
Note that $\mathfrak{g} (\ell) >0 $ whenever $p \ell + \epsilon > 2-q$. Define $\sigma_i = \mathfrak{g} (\sigma_{i-1})$ for $i=1,2,3, \cdots.$

\begin{align*}
\mathfrak{g} (\sigma_0) < \sigma_0 &\Leftrightarrow \frac{p\sigma_0 +q-2+\epsilon}{1-q}< \beta-2
\\
&\Leftrightarrow  p\sigma_0 +q-2+\epsilon<(\beta-2)(1-q)
\\
&\Leftrightarrow p(\beta-2)+q(\beta-1)+\epsilon< \beta.
\end{align*}
Therefore, by \eqref{5.6}, we get $\sigma_1 < {\sigma_0}$. Again, using the linearity of $\mathfrak{g}$, we have 
$$\sigma_{i+1}-\sigma_i=\left(\frac{p}{1-q}\right)^{i}(\sigma_1 - \sigma_0)<0\quad \text{for}\;\; i=1,2, 3, \cdots.$$ 
Thus, $\{\sigma_i\}$ forms a strictly decreasing sequence. Since
$$\sigma_{i+1} +2=q\sigma_{i+1}+\frac{p \sigma_i +q-2+\epsilon}{1-q}(1-q)+2>q(1+\sigma_{i+1})+p \sigma_i,$$ then taking $c$ small enough we see that \eqref{5.3} holds for $\tilde\varphi_{\sigma_{i+1}}(x):= c |x|^{-\sigma_{i+1}}$ provided we set $\sigma=\sigma_i.$

We first consider $i=0$. Since our assumptions $p\sigma_0> 2-q$, we have $\sigma_1=\mathfrak{g} (\sigma_0)>0.$ The above inequality becomes $$p\sigma_0+q(\sigma_1+1)<\sigma_1+2,$$
yielding \eqref{5.3} with $\sigma=\sigma_0$. Due to the fact that \eqref{5.1} holds with $\sigma=\sigma_0$, we know that \eqref{eq5.2} is in force for $\theta=\sigma_1.$

Now we claim that there exists $n\geq 1$ such that $p\sigma_n\leq 2-q$ and \eqref{5.1} holds for $\sigma=\sigma_n (<\sigma_0=\beta-2)$. Indeed, once we have such a  $\sigma_n$,
we can repeat the argument of Case 2 to obtain that $u(x) \geq C_{\sigma_{n+1}} |x|^{-\sigma_{n+1}} \text{ in } \bar \Omega \cap \{|x| \geq 1 \}.$ With the choice of $\sigma_{n+1}\leq \theta$, it is evident that we obtain $u(x) \geq C_{\sigma_{n+1}} |x|^{-\sigma_{n+1}}\geq C|x|^{-\theta} \text{ in } \bar \Omega \cap \{|x| \geq 1 \}, i.e., \eqref{eq5.2} holds.$  We proceed the proof of the last claim by considering two cases. If $\frac{p}{1-q}<1$, then $\mathfrak{g}$ is a contraction map with a negative fixed point 
$-\frac{2-q-\epsilon}{1-q-p}$. It follows from contraction mapping principle that $\sigma_i$ tends to this negative fixed point. Hence, there exists ${n}\geq 1$ such that $p \sigma_{n} \in (0, 2-q]$ and $p \sigma_{n-1}>2-q$. If $\frac{p}{1-q}\geq 1$, then $\sigma_n \rightarrow  -\infty$ as $n \rightarrow \infty$ using the monotonicity of $\{\sigma_n\}$, and therefore, there exists ${n}\geq 1$ such that $p \sigma_{n} \in (0, 2-q]$ and $p \sigma_{n-1}>2-q$. This proves our claim and completes the proof.
\end{proof}
Lemma 3.2 follows an iteration method where we improve the lower bound for $u$ in every iteration. It's worth noting that the conditions $0< q\leq 1$ and $p(\beta-2)+q(\beta-1)< \beta$ become crucial for us to initiate the iteration. Next we are concerned with the proof of Theorem 1.1.
\begin{proof}[Proof of Theorem \ref{thm:1.1}]Choose $\theta > 0$ small enough such that $p\theta<1$. Let $\bar \theta \in(0,1)$, which implies $p\theta+(\bar \theta-1)(1-q)<1.$ For $\varepsilon \in (0,1)$, set $\varphi_{\varepsilon} (x) := -\varepsilon|x|^{\bar \theta}$. By Lemma 3.2, we have $u\geq C_\theta |x|^{-\theta}$ in $\bar \Omega \cap \{|x| \geq 1 \}$. Fix $0<k\leq C_\theta^p$, a direct calculation yields 
\begin{equation*}
\begin{aligned}
&-\mathcal{M}^-_{\lambda,\Lambda}(D^2 \varphi_{\varepsilon})-k |x|^{-p\theta}|\nabla \varphi_{\varepsilon}|^q\\
=&\varepsilon\bar \theta\left[\Lambda(N-1)+\lambda(\bar\theta-1)\right]|x|^{\bar \theta-2}-k\varepsilon^q \bar \theta^q|x|^{-p\theta+q(\bar\theta-1)}\\
\leq&|x|^{-p\theta+q(\bar\theta-1)}\varepsilon^q\bar \theta^q\left[|\Lambda(N-1)+\lambda(\bar\theta-1)||x|^{\bar \theta-2+p\theta-q(\bar\theta-1)}-k \right]\ \text{for} \ \ x \neq 0.
\end{aligned}
\end{equation*}
Since $p\theta+(\bar \theta-1)(1-q)<1,$ we have that $\bar \theta-2+p\theta-q(\bar\theta-1)<0.$ Thus, there exists $0<r_{k}<+\infty$ large enough, satisfying $$-\mathcal{M}^-_{\lambda,\Lambda}(D^2 \varphi_{\varepsilon})<k |x|^{-p\theta}|\nabla \varphi_{\varepsilon}|^q \ \ \text{for} \ |x|\geq r_{k}$$
and $$-\mathcal{M}^-_{\lambda,\Lambda}(D^2 u)\geq u^{p} |\nabla u|^{q}\geq C_\theta^p |x|^{-p\theta}|\nabla u|^{q}\geq k |x|^{-p\theta}|\nabla u|^q \ \ \text{for} \ |x|\geq r_{k}.$$ Next  we show that
\begin{equation}\label{5.7}
u(x) \geq \min_{\bar B_{r_k}} u := \rho_0 \text{ in } \R^N.
\end{equation}
To establish \eqref{5.7}, we define $\tilde \varphi_{\varepsilon} := \rho_0 + \varphi_{\varepsilon}$. So $$-\mathcal{M}^-_{\lambda,\Lambda}(D^2 \tilde \varphi_{\varepsilon} )< k |x|^{-p\theta}|\nabla \tilde \varphi_{\varepsilon} |^q \ \ \text{for} \ |x|\geq r_{k}.$$
Applying the analogous argument as in the proof of Lemma 3.2, we obtain $u\geq \tilde \varphi_{\varepsilon} $ in 
$\{|x|\geq r_{k}\}$ for all $\varepsilon>0$. When $|x|\leq r_{k}$, we have $u(x) \geq \rho_0\geq \tilde \varphi_{\varepsilon} $. Since $r_{k}$ is independent of $\varepsilon$, then letting $\varepsilon \rightarrow 0$, this gives us $u(x) \geq \rho_0$
in $\R^N$. Thus, $u$ attains its minimum in the ball 
$\bar{B}_{r_k}$.
Using Lemma 2.2, it then follows that $u \equiv \rho_0$, completing the proof. 
\end{proof}

\section{LIOUVILLE-TYPE THEOREM AND EXISTENCE OF RADIAL SUPERSOLUTIONS}
As can be seen from the proof of Lemma 3.2, the above method imposes a restriction on the range of $q$ and does not include the endpoint case. For the sake of obtaining an optimal Liouville theorem, we will consider radial solutions in this section. For the radial solutions we discussed, we will denote $u(x)=v(r),$ where $r=|x|$.
\begin{lem}\label{lem2.2}
If $u\in C^2(\mathbb{R}^N)$ is a non-constant positive radial classical solution of \eqref{1.7}, then $v'(r)\leq0$ for any $r\geq0$.
\end{lem}
\begin{proof} Since $v$ is $C^2$, we have $v'(0)=0$. It is sufficient to show that $v'(r)\leq0$ for any $r>0$. By contradiction let us assume there exists $r_1>0$ such that $v'(r_1)>0.$ We can compute that
$$D^2u(x)=\left(\frac{v''(|x|)}{|x|^2}-\frac{v'(|x|)}{|x|^3} \right) x\otimes x+ \frac{v'(|x|)}{|x|}I,\ x\neq0$$
where $x\otimes x$ is the matrix whose entries are $x_ix_j$, and it follows from Lemma 2.4 that the eigenvalues of $D^2u$ are $v''(r)$, which is simple, and $v'(r)/r,$ which has multiplicity $N-1.$ 

If $v''(r_1)\geq0,$ then $$-\mathcal{M}^-_{\lambda,\Lambda}\left(\left(\frac{v''(r_1)}{r_1^2}-\frac{v'(r_1)}{r_1^3} \right) x\otimes x+ \frac{v'(r_1)}{r_1}I\right)=-\lambda\left(v''(r_1)+\frac{(N-1)v'(r_1)}{r_1}\right)<0,$$
which leads to a contradiction since $-\mathcal{M}^-_{\lambda,\Lambda}(D^2u)\geq u^p|\nabla u|^q\geq 0 \ \text{in}\ \mathbb{R}^N.$

If $v''(r_1)<0,$ then by $v'(0)=0$ and $v'(r_1)>0$, there exists $r_2\in[0,r_1)$ such that $v'(r_2)=0$ and $v'(r)>0$, $\forall \ r\in(r_2,r_1).$ Thus, there exists $r_3\in(r_2,r_1)$ such that $v'(r_3)>0$ and $v''(r_3)\geq0$. By \eqref{1.7} and $-\mathcal{M}^-_{\lambda,\Lambda}(D^2v(r_3))<0$, we deduce a contradiction. Therefore, $v'(r)\leq0$ for any $r\geq0$.
\end{proof}
Next, we aim at completing the proof of Theorem 1.2.
\begin{proof}[Proof of Theorem \ref{thm:1.2}] Assume that there exists a non-constant positive radial supersolution $u$ of \eqref{1.1}. We can assume, without loss of generality, that $\lim_{r \to +\infty} v(r) =l= 0.$ Since $u>0$, we have $ l\geq0.$ If $l>0,$ then $\overline{u}=u-l$ is a non-constant radial supersolution of \eqref{1.1} and $\lim_{r \to +\infty}\overline{v}(r)=0,$ where $\overline{u}(x)=\overline{v}(r)$. It follows by Lemma 2.2 that $\overline{u}>0.$ By Lemma 4.1, $v'\leq 0$ and \begin{equation}\label{eq:2.2}
-\mathcal{M}^-_{\lambda,\Lambda}\left(\left(\frac{v''(r)}{r^2}-\frac{v'(r)}{r^3} \right) x\otimes x+ \frac{v'(r)}{r}I\right)\geq v^p|v'(r)|^q, \ \text{for all} \ r>0.
\end{equation}  We make the change of variables $ s=\phi(r)=r^{2-\beta} $ and $ w(s) = v(r) $. It can be obtained through simple calculations that $\mathcal{M}^-_{\lambda,\Lambda}\left(D^2\Phi(x)\right)=0,$ where $\Phi(x)=\phi(r)$. Since $N>2$, we obtain that $\beta>2$ and $\phi'(r)<0$ in $(0,+\infty)$. So $w'\geq0$. Substituting $v'=w'\phi'$ and $v''=w''(\phi')^2+w'\phi''$ into \eqref{eq:2.2}, it follows from Lemma 2.3 that 
\begin{equation*}
\begin{aligned}
w^p|w'\phi'|^q&\leq-\mathcal{M}^-_{\lambda,\Lambda}\left(w''\left(\phi'(r)\right)^2\frac{x\otimes x}{r^2}+w'\left[\left(\frac{\phi''(r)}{r^2}-\frac{\phi'(r)}{r^3} \right) x\otimes x+ \frac{\phi'(r)}{r}I\right]\right)\\
&\leq-\mathcal{M}^-_{\lambda,\Lambda}\left(w''\left(\phi'(r)\right)^2\frac{x\otimes x}{r^2}\right)-\mathcal{M}^-_{\lambda,\Lambda}\left(w'\left[\left(\frac{\phi''(r)}{r^2}-\frac{\phi'(r)}{r^3} \right) x\otimes x+ \frac{\phi'(r)}{r}I\right]\right)\\
&\leq-\mathcal{M}^-_{\lambda,\Lambda}\left(w''\left(\phi'(r)\right)^2\frac{x\otimes x}{r^2}\right)-w'\mathcal{M}^-_{\lambda,\Lambda}\left(D^2\Phi(x)\right)\\
&\leq-\frac{\left(\phi'(r)\right)^2}{r^2}\mathcal{M}^-_{\lambda,\Lambda}(w''x\otimes x).
\end{aligned}
\end{equation*}

We claim that $w''(s)\leq0$ for $s>0$. Indeed, if there exists some point $s_0>0$ such that $w''(s_0)>0$, then at the point we have $0>-\lambda(\phi')^2w''\geq w^p|w'\phi'|^q\geq 0,$ which leads to a contradiction. Therefore, $\mathcal{M}^-_{\lambda,\Lambda}(w''x\otimes x)= \Lambda r^2w'',$ which implies that
$$- w''\geq\frac{1}{\Lambda} w^p|w'|^q|\phi'(r)|^{q-2}=(\beta-2)^{q-2}{\Lambda}^{-1}s^{\frac{(1-\beta)(q-2)}{2-\beta}}w^p|w'|^q.$$
So for some $ c>0 $, $w$ satisfies 
\begin{equation}\label{eq:2.3}
\left\{
\begin{aligned}
  -w'' &\geq cs^{-\theta}w^p(w')^q, \ \ s>0, \\
  w(0) &= 0,
\end{aligned}
\right.
\end{equation}
where $\theta=\frac{(\beta-1){(2-q)}}{\beta-2}.$ By exploiting $p(\beta-2)+q(\beta-1)\leq\beta$, together with $p\geq0$ and $\beta>2$, it follows that $q<2,$ which, in turn, gives $\theta>0.$ 

We claim that there exists $s_1>0$ such that $w'(s)>0$ in $(0,s_1]$. Thanks to the fact that $v$ is non-constant and $v'(r)\leq0$, there exists $r_1>0$ such that $v'(r_1)<0$, which implies $w'(s_1)>0$, where $s_1=\phi(r_1)=r_1^{2-\beta}$. Since $w''(s)\leq0$, we have $w'(s)>0$ in $(0,s_1]$. 

The mean value theorem gives $w(s) = w'(\xi)s \geq w'(s)s$, where $\xi\in(0,s)$. Hence,
\begin{equation}\label{eq:2.4}
0 < w'(s) \leq\frac{w(s)}{s} \text{ in } (0,s_1).
\end{equation}
The monotonicity of $w'$ implies that $w(s) \geq C_0s$ for some $C_0 > 0$ and every $s \in (0,s_1)$. We divide the inequality in \eqref{eq:2.3} by $(w')^{q-1}$ and integrate in $(s,s_1)$ to arrive at

\begin{equation*}
  w'(s)^{2-q} \geq (2-q)c\int_{s}^{s_1}\frac{w^p(t)}{t^\theta}w'(t)\,dt
\end{equation*}
for every $s \in (0,s_1)$. Hence, taking advantage of \eqref{eq:2.4}, we derive

\begin{equation}
\label{eq:2.5}
\left( \frac{w(s)}{s} \right)^{2-q} \geq (2-q)c\int_{s}^{s_1}w^{p-\theta}(t)\left( \frac{w(t)}{t} \right)^\theta w'(t)\,dt
\end{equation}
for $s \in (0,s_1)$. Taking into account that $w(s) \geq C_0s$, \eqref{eq:2.5} implies

\begin{equation*}
  \left( \frac{w(s)}{s} \right)^{2-q} \geq (2-q)cC_0^\theta \int_{s}^{s_1}w^{p-\theta}(t)w'(t)\,dt = (2-q)cC_0^\theta \int_{w(s)}^{w(s_1)} \tau^{p-\theta}\,d\tau.
\end{equation*}

As $p(\beta-2)+q(\beta-1)\leq\beta$, we deduce that $\int_{0}^{w(s_1)} \tau^{p-\theta}\,d\tau= +\infty$. Since $w(0) = 0$, we get that $\lim_{s \rightarrow 0}w(s)/s = +\infty$. Thus, there exists $s_2\in(0,s_1)$ such that $w(s) \geq s$ in $(0,s_2)$. By using a similar method, we infer that
 \begin{equation}\label{eq:3.5}
  \left( \frac{w(s)}{s} \right)^{2-q} \geq (2-q)c\int_{s}^{s_2}w^{p-\theta}(t)\left( \frac{w(t)}{t} \right)^\theta w'(t)\ dt, \ s \in (0,s_2).
\end{equation}
Substituting the inequality $w(s) \geq s$ into \eqref{eq:3.5}, it holds
\begin{equation*}
  \left(\frac{w(s)}{s}\right)^{2-q} \geq (2-q)c\int_{w(s)}^{w(s_2)}\tau^{p-\theta}\,d\tau =: H(w(s)) \ \  \text{in} \ \ (0, s_2).
\end{equation*}
Substitute the above inequality into \eqref{eq:3.5}, so we have
\begin{equation*}
\begin{aligned}
  \left( \frac{w(s)}{s} \right) ^ {2-q} & \geq (2-q)c\int_{s}^{s_2} w^{p-\theta}(t) H^{\frac{\theta}{2-q}}(w(t)) w'(t)\,dt \\
  &=-\int_{w(s)}^{w(s_2)} H'(\tau) H^{\frac{\theta}{2-q}}(\tau)\,d\tau = \frac{H^{\frac{\theta}{2-q} + 1}(w(s))}{\frac{\theta}{2-q} + 1},
\end{aligned}
\end{equation*}
using $H(w(s_2)) = 0$. It is possible to iterate this procedure to obtain two sequences $\{a_k\}_{k=1}^{+\infty}$ and $\{b_k\}_{k=1}^{+\infty}$ given by $a_1 = 1$, $ a_k = \left( \frac{\theta}{2-q} \right) a_{k-1} + 1, b_1 = 1, b_k = b_{k-1}^{\frac{\theta}{2-q}}a_k $ such that
\begin{equation}
\label{eq:2.6}
    \left( \frac{w(s)}{s} \right) ^ {2-q} \geq \frac{H^{a_k}\left(w(s)\right)}{b_k} \text{ in } (0,s_2) \text{ for every }k\geq 1.
\end{equation}
We now estimate the terms $a_k$ and $b_k$. Explicit computations show that
\begin{equation*}
  a_k = \sum_{j=0}^{k-1} \left( \frac{\theta}{2-q} \right) ^ j = \frac{\left ( \frac{\theta}{2-q} \right) ^ k - 1}{\frac{\theta}{2-q}-1},
\end{equation*}
which implies that
\begin{equation}
\label{eq:2.7}
  \left( \frac{\theta}{2-q} \right) ^ {k-1} \leq a_k \leq C_1 \left ( \frac{\theta}{2-q} \right) ^ {k-1}
\end{equation}
for some positive constant $C_1>1$. It is easy to get that $ b_k \leq C_1 b_{k-1}^{\frac{\theta}{2-q}} \left ( \frac{\theta}{2-q} \right) ^ {k-1} $ for $ k \geq 1$. Iterating this inequality from $k = 1$, we see that
\begin{equation*}
  b_k \leq C_1^{\sum_{j=0}^{k-1} \left( \frac{\theta}{2-q} \right) ^ j} \left( \frac{\theta}{2-q} \right) ^ {\sum_{j=0}^{k-1} (k-1-j) \left( \frac{\theta}{2-q} \right) ^ j }
\end{equation*}
for $k \geq 1$. Finally it follows that
\begin{equation}
\label{eq:2.8}
  b_k \leq C_2^{\left( \frac{\theta}{2-q} \right) ^ {k-1}} \ \text{for some} \ C_2>1.
\end{equation}
Take $\delta \in (0,s_2)$ such that $ H(w(s))>2C_2 $ in $(0,\delta)$. Plug \eqref{eq:2.7} and \eqref{eq:2.8} into \eqref{eq:2.6}, so
\begin{equation*}
  \left( \frac{w(s)}{s} \right) ^ {2-q} \geq 2^{\left( \frac{\theta}{2-q} \right) ^ {k-1}} \text{ in } (0,\delta) \text{ for every }k\geq 1.
\end{equation*}
Letting $ k \rightarrow +\infty $, and observing that $ \theta > 2-q $, we reach a contradiction. As a result, any positive radial classical supersolution $u$ of \eqref{eq:2.2} is a constant. This concludes the proof.
\end{proof}
We will show Theorem 1.3, the proof technique of which is based on Peano's result and Schauder's fixed point theorem.
\begin{proof}[Proof of Theorem \ref{thm:1.3}] Choosing $c>0$ such that $\lambda c(\beta-2)^{2-q}>1$, for some $s_0>0$ and $\alpha > 0 $, consider the Cauchy problem
\begin{equation}
\label{eq:2.9}
\left\{
  \begin{aligned}
    -w'' &= cs^{-\theta}w^p(w')^q, \ \ s \in (0,s_0), \\
    w(0) &= 0, \ \ w'(0)= \alpha,
  \end{aligned}\right.
\end{equation}
where $\theta=\frac{(\beta-1){(2-q)}}{\beta-2}.$ If $q\geq2,$ then $-\theta\geq0$. It follows by Peano's result(see \cite[Theorem 2.19]{T17})  that there exists at least one positive solution of \eqref{eq:2.9}, defined in an interval $[0,s_1]\subset[0,s_0]$ for some enough small $s_1>0$. 

If $0< q<2,$ then $\theta>0.$ Denote $z_\alpha(s) = \alpha s $. In the Banach space $X = \{ z\in C^1 [0, s_0]: z(0) = 0\}$ endowed with the standard $ C^1 $ norm $||z||_{C^1} = \max\{||z||_\infty,||z'||_\infty\}$, consider the set $B = \{z \in X: ||z - z_\alpha||_{C^1} \leq \alpha/2\}$, which is closed and convex. For $ z \in B, $ we define the integral operator
\begin{equation*}
  Tz(s) = \alpha s- c\int_{0}^{s}\int_{0}^{t}\tau^{-\theta}z^p(\tau)|z'(\tau)|^q\,d\tau\,dt,\quad s \in [0,s_0].
\end{equation*}

We claim that $ T $ is well-defined and maps $ B $ into $ B $. For every $z \in B $, we have $\alpha s /2 \leq z \leq 3\alpha s/2$ and $\alpha/2   \leq z' \leq 3\alpha/2   $ in $[0,s_0]$. Therefore, we derive
\begin{equation}
\label{eq:2.10}
\begin{aligned}
|(Tz)'(s) - \alpha| &= c\int_{0}^{s} \tau^{-\theta} z^p(\tau)|z'(\tau)|^q\,d\tau \\
&\leq \tilde{c} \left( \frac{3\alpha}{2} \right) ^ {q + \theta - 1} \int_{0}^{s} z^{p-\theta}(\tau) z'(\tau) \,d\tau \\
&\leq \tilde{c} \left( \frac{3\alpha}{2} \right) ^ {q + \theta - 1} \int_{0}^{\frac{3\alpha}{2} s} t^{p-\theta} \,dt \\
&\leq \tilde{c} \alpha^ {p+q} s_0^{p-\theta+1} \leq \frac{\alpha}{2}
\end{aligned}
\end{equation}
in $[0,s_0]$, taking $ \alpha $ small enough, where $\tilde{c}=\tilde{c}(c,p,q,\beta)>0$ (observe that $p-\theta+1>0$ and $p+q>1$ since $\beta>2$ and $p(\beta-2)+q(\beta-1)> \beta$). It follows in a similar way that $ |Tz(s) - z_\alpha(s)| \leq \alpha/2 $. Thus, $ T $ is well defined and maps $ B $ into $ B $.

To show that $ T $ is compact, let $ \{z_n\}_{n=1}^{\infty} $ be an arbitrary sequence and denote $ w_n = Tz_n $. It follows by \eqref{eq:2.10} that $ \{w'_n\}_{n=1}^{\infty} $ is uniformly bounded in $ [0,s_0] $, so $ \{w_n\} $ is equicontinuous and uniformly bounded. Hence, passing to a subsequence, which we still denote $ \{w_n\}_{n=1}^{\infty} $, we may assume that $ w_n \rightarrow w $ uniformly in $ [0,s_0] $ for some $ w \in  C[0,s_0] $. We claim that $ w \in C^1 [0,s_0] $ and $ w'_n \rightarrow w' $ uniformly in $ [0,s_0] $. Observe that $ |w''_n(s)| =cs^{-\theta}z_n^p(s)|z_n'(s)|^q$ is uniformly bounded in any compact subset of $ (0,s_0] $. Hence, by means of $Arzel\acute{a}-Ascoli's$ theorem and a diagonal argument, we may also assume that $ w'_n \rightarrow \overline{w} $ uniformly in any compact subset of $ (0,s_0] $ for some $ \overline{w} \in C(0,s_0] $. It follows that $ w \in C^1 [\delta,s_0] $ for $ 0<\delta < s_0 $ and $ \overline{w} = w'$ in $[\delta,s_0] $. But the convergence is indeed uniform in $ [0,s_0] $ (defining $ w'(0) = \alpha $). To prove it, we take $ \varepsilon > 0 $. In light of \eqref{eq:2.10}, we have
$$|w'_n(s) - \alpha| \leq \tilde{c} \alpha^ {p+q} \delta^{p-\theta+1}, \ s\in[0,\delta],$$
and the same is true for $ w(s) $ by passing to the limit. Hence,
\begin{equation*}
  |w'_n(s) - w'(s)| \leq 2\tilde{c} \alpha^ {p+q} \delta^{p-\theta+1} \leq \varepsilon
\end{equation*}
provided $ s \in [0,\delta] $ and $\delta$ small enough. Since $ w'_n \rightarrow w' $ uniformly in $ [\delta,s_0] $, we also have $ |w'_n(s) - w'(s)| \leq \varepsilon $ for $ s \in [\delta,s_0] $ if $n$ is large enough. Thus, $ w'_n \rightarrow w' $ uniformly in $ [0,s_0] $, that is, $ w_n \rightarrow w $ in $ X $ and $ T $ is compact.

The continuity of $ T $ is shown by using a similar argument. As a consequence, we can apply Schauder's fixed point theorem to obtain a fixed point $ w \in B $ of $ T $, which is a solution of \eqref{eq:2.9} with $ w > 0 $ in $ (0,s_0] $.  

All in all, for $q>0$, there exists a positive solution $w$ of \eqref{eq:2.9} in $ (0,s_1]\subset (0,s_0]$ and $w''(s)\leq0,\ s\in (0,s_1]$. Since $w'(0)=\alpha>0$, we deduce that there exists $s_2\in(0,s_1]$ such that $w'(s)>0$ in $(0,s_2)$. Let $s=\phi(r)=r^{2-\beta} $, $ w(s) = v(r) $ and $\Phi(x)=\phi(r)$. By Lemma 2.3 and \eqref{eq:2.9}, we compute that \\ \begin{equation*}
\begin{aligned}
&-\mathcal{M}^-_{\lambda,\Lambda}\left(\left(\frac{v''(r)}{r^2}-\frac{v'(r)}{r^3} \right) x\otimes x+ \frac{v'(r)}{r}I\right)\\
=&-\mathcal{M}^-_{\lambda,\Lambda}\left(w''\left(\phi'(r)\right)^2\frac{x\otimes x}{r^2}+w'\left[\left(\frac{\phi''(r)}{r^2}-\frac{\phi'(r)}{r^3} \right) x\otimes x+ \frac{\phi'(r)}{r}I\right]\right)\\
\geq&-\mathcal{M}^+_{\lambda,\Lambda}\left(w''\left(\phi'(r)\right)^2\frac{x\otimes x}{r^2}\right)-w'\mathcal{M}^-_{\lambda,\Lambda}\left(\left[\left(\frac{\phi''(r)}{r^2}-\frac{\phi'(r)}{r^3} \right) x\otimes x+ \frac{\phi'(r)}{r}I\right]\right)\\
\geq& -\lambda w''\left(\phi'(r)\right)^2-w'\mathcal{M}^-_{\lambda,\Lambda}\left(D^2\Phi(x)\right)
=\lambda cs^{-\theta}w^p(w')^q\left(\phi'(r)\right)^2\\
=&\lambda c(\beta-2)^{2-q}w^p|w'\phi'|^q
\geq v^p|v'|^q,\ \ r\in(s_2^{\frac{1}{2-\beta}},+\infty),
\end{aligned}
\end{equation*}
where the last inequality follows from the choice of $c$. Thus, $v$ is a supersolution of \eqref{1.1} in $(s_2^{\frac{1}{2-\beta}},+\infty)$. It is easily checked that $$\tilde{v}(r) := 
\begin{cases} 
v(r), & r \geq R_1, \\ 
v(R_1), & r < R_1 ,
\end{cases}$$ is a non-constant positive radial continuous viscosity supersolution of \eqref{1.1} for $R_1>s_2^{\frac{1}{2-\beta}}$ large enough. Thus, this concludes the proof of Theorem 1.3.
\end{proof}

\section*{Acknowledgments}{This work was partially supported by the National Natural Science Foundation of China (No. 12271423). }

\end{CJK}
\end{document}